\documentclass[11pt]{article}
\usepackage[nottoc]{tocbibind}
\usepackage{amsmath,amsthm,amssymb,mathtools,thmtools,thm-restate}
\usepackage[british]{babel}
\usepackage{geometry}
\usepackage{enumitem}
\usepackage{alphalph}
\usepackage{dsfont}
\usepackage{graphicx}
\usepackage[font={footnotesize}]{caption}
\usepackage{subcaption}
\usepackage[dvipsnames,table]{xcolor}
\usepackage{tikz}
\usetikzlibrary{shapes.geometric,calc,patterns,decorations.pathreplacing}
\definecolor{darkblue}{rgb}{0,0,0.5}
\usepackage[
hypertexnames=false,
bookmarksopen=true,
bookmarksopenlevel=1,
colorlinks=true,
linkcolor=darkblue,
linktoc=page,
citecolor=darkblue,
urlcolor=darkblue
]{hyperref}
\usepackage[capitalise,nameinlink,noabbrev]{cleveref}

\numberwithin{equation}{section}

\theoremstyle{plain}
\newtheorem{theorem}{Theorem}[section]
\newtheorem{lemma}[theorem]{Lemma}
\newtheorem{prop}[theorem]{Proposition}

\newtheorem{conjecture}[theorem]{Conjecture}

\newtheorem{remark}[theorem]{Remark}

\theoremstyle{definition}

\newtheorem{question}[theorem]{Question}

\crefname{theorem}{Theorem}{Theorems}
\crefname{lemma}{Lemma}{Lemmas}
\crefname{prop}{Proposition}{Propositions}
\crefname{corollary}{Corollary}{Corollaries}
\crefname{conjecture}{Conjecture}{Conjectures}
\crefname{problem}{Problem}{Problems}
\crefname{observe}{Observation}{Observations}
\crefname{fact}{Fact}{Facts}
\crefname{setup}{Setup}{Setups}
\crefname{remark}{Remark}{Remarks}
\crefname{example}{Example}{Examples}
\crefname{defn}{Definition}{Definitions}
\crefname{construction}{Construction}{Constructions}
\crefname{question}{Question}{Questions}
\crefname{section}{Section}{Sections}
\crefname{appendix}{Appendix}{Appendices}
\crefname{figure}{Figure}{Figures}

\newcounter{claim}
\newcounter{step}
\renewcommand{\thestep}{\arabic{step}}
\makeatletter
\renewenvironment{proof}[1][\proofname]{\par
  \setcounter{step}{0}%
  \pushQED{\qed}\normalfont\topsep6\p@\@plus6\p@\relax
  \trivlist\item[\hskip\labelsep\bfseries #1\@addpunct{.}]\ignorespaces
}{\popQED\endtrivlist\@endpefalse}
\newenvironment{claimproof}{\par
  \pushQED{\qed}\normalfont\topsep6\p@\@plus6\p@\relax
  \trivlist\item[\hskip\labelsep\itshape Proof of claim:]\ignorespaces
}{\popQED\endtrivlist\@endpefalse}
\makeatother
\newenvironment{lateproof}[1]{\begin{proof}[Proof of #1]}{\end{proof}}

\newenvironment{claim}[1][]{\refstepcounter{claim}\par\medskip\noindent
  \textit{Claim~\theclaim.\if\relax\detokenize{#1}\relax\else\ (#1)\fi}\ \itshape\ignorespaces}%
  {\par\medskip}
\crefname{claim}{Claim}{Claims}

  {\par\medskip}
\crefname{step}{Step}{Steps}

\newcounter{propcounter}
\makeatletter
\g@addto@macro\thmt@innercounters{,propcounter}
\makeatother
\newenvironment{props}{%
  \stepcounter{propcounter}%
  \edef\propletter{\AlphAlph{\value{propcounter}}}%
  \begin{enumerate}[label={\upshape\textbf{\propletter\arabic*}},ref={\propletter\arabic*},leftmargin=*]%
}{\end{enumerate}}

\newcommand{\N}{\mathbb{N}}

\newcommand{\R}{\mathbb{R}}

\def\eps{{\varepsilon}}

\newcommand{\MP}{\mathcal{MP}}

\newif\iflongpaper
\longpaperfalse

\begin{document}

\title{A proof of Wegner's conjecture for sufficiently large maximum degree}

\author{Yuxuan Lu\thanks{\raggedright Mathematical Research Center, Shandong University, Jinan 250100, China. \emph{Email}: \href{mailto:yuxuanlu_sdu@mail.sdu.edu.cn}{\texttt{yuxuanlu\_sdu@mail.sdu.edu.cn}}.}
\and Guanghui Wang\thanks{\raggedright School of Mathematics, Shandong University, Jinan 250100, China. \emph{Email}: \href{mailto:ghwang@sdu.edu.cn}{\texttt{ghwang@sdu.edu.cn}}.}}

\date{}

\maketitle

\begin{abstract}
The square $G^2$ of a graph $G$ is the graph on $V(G)$ in which two distinct vertices are adjacent if and only if their distance in $G$ is at most two. Wegner conjectured that every planar graph $G$ of maximum degree $\Delta\ge 8$ satisfies $\chi(G^2)\le\lfloor 3\Delta/2\rfloor+1$. We prove this for sufficiently large $\Delta$.
\end{abstract}

\section{Introduction}\label{sec:intro}

We use the standard terminology and notation of graph theory. For a positive integer $k$, the \emph{$k$th power} $G^k$ of a graph $G$ has vertex set $V(G)$, with two distinct vertices adjacent if and only if their distance in $G$ is at most $k$. A \emph{$k$-distance colouring} of $G$ is a proper colouring of $G^k$. When $k=2$, we call $G^2$ the \emph{square} of $G$ and a proper colouring of $G^2$ a \emph{square colouring} of $G$. Square colouring has a range of applications. For example, in a radio network $G$ with bidirectional links operating on a single channel, $\chi(G^2)$ is the minimum number of slots needed for each station to broadcast once to all its neighbours without interference~\cite[Section~IV]{ramanathanlloyd1993}.

In 1977, Wegner~\cite{wegner1977} related distance colouring to the degree--diameter problem. Let $\mathcal G_\Delta$ be the family of graphs of maximum degree at most $\Delta$, and let $n_k(\mathcal G_\Delta)$ be the largest order of a graph in this family with diameter at most $k$. Wegner proposed the following conjecture.

\begin{conjecture}[{Wegner~\cite[p.~8]{wegner1977}}]\label{conj:wegner-general}
For all $\Delta\ge3$ and $k\ge1$,
\[
n_k(\mathcal G_\Delta)
= \max_{G\in\mathcal G_\Delta}\omega(G^k)
= \max_{G\in\mathcal G_\Delta}\chi(G^k).
\]
The same equalities hold when $\mathcal G_\Delta$ is restricted to planar graphs throughout.
\end{conjecture}

Since $G^k$ is complete whenever $G$ has diameter at most $k$, we always have
\[
n_k(\mathcal G_\Delta)
\le \max_{G\in\mathcal G_\Delta}\omega(G^k)
\le \max_{G\in\mathcal G_\Delta}\chi(G^k).
\]
For $G\in\mathcal G_\Delta$, greedy colouring gives
\[
\chi(G^k)\le\Delta(G^k)+1\le 1+\Delta\sum_{i=0}^{k-1}(\Delta-1)^i.
\]
For $k=2$, this gives $\chi(G^2)\le\Delta^2+1$, with equality for the Petersen graph ($\Delta=3$) and the Hoffman--Singleton graph ($\Delta=7$)~\cite{hoffmansingleton1960}. For $\Delta\in\{4,5\}$, Cranston and Rabern's bound $\chi(G^2)\le\Delta^2-1$~\cite{cranstonrabern2016} is attained by the graphs of diameter two in Figures~2 and~3 of Wegner~\cite[p.~3]{wegner1977}.

For lower bounds, Brown's construction~\cite[Section~3]{brown1966} gives $n_2(\mathcal G_\Delta)\ge\Delta^2-\Delta+1$ for infinitely many $\Delta$. Delorme~\cite{delorme1985} proved that $n_k(\mathcal G_\Delta)\sim\Delta^k$ as $\Delta\to\infty$ for $k=3,5$. In 2026, Cames van Batenburg and Korsky~\cite{ck2026} proved this for every fixed $k$. Together with the greedy bound, this gives
\[
n_k(\mathcal G_\Delta) \sim \max_{G\in\mathcal G_\Delta}\omega(G^k)
\sim \max_{G\in\mathcal G_\Delta}\chi(G^k) \sim \Delta^k.
\]
Here $f\sim g$ means that $f/g\to1$ as $\Delta\to\infty$ with $k$ fixed.

The planar case of \cref{conj:wegner-general} for $k=1$ is the Four Colour Theorem. For $k=2$, Hell and Seyffarth~\cite{hell1993} determined the largest order of a planar graph of diameter at most two and maximum degree at most $\Delta$ for $\Delta\ge8$, and Yang, Lin and Dai~\cite{yang2002} determined it for $\Delta\le7$. With these values, the planar case of \cref{conj:wegner-general} for $k=2$ takes the following form.

\begin{conjecture}[Wegner~\cite{wegner1977}]\label{conj:wegner}
Every planar graph $G$ of maximum degree $\Delta\ge3$ satisfies
\[
\chi(G^2)\le
\begin{cases}
7 & \text{if } \Delta=3,\\
\Delta+5 & \text{if } 4\le\Delta\le7,\\
\lfloor3\Delta/2\rfloor+1 & \text{if } \Delta\ge8.
\end{cases}
\]
\end{conjecture}

\begin{figure}[tbp]
\centering
\begin{tikzpicture}[font=\small,line width=.5pt,
    vertex/.style={circle,fill=black,inner sep=0pt,minimum size=4pt},
    branch/.style={vertex,minimum size=5pt},
    focus/.style={draw=blue!70!black,line width=1pt}]
  \foreach \dx/\panel in {0/1,6.8/2}{
    \begin{scope}[xshift=\dx cm]
      \coordinate (x) at (-1.85,0); \coordinate (y) at (1.85,0);
      \coordinate (z) at (0,3.20);
      \ifnum\panel=1
        \draw (x)--(y);
        \foreach \h in {.30,.62}{
          \draw (x)--(0,-\h)--(y);
          \node[vertex] at (0,-\h) {};
        }
        \node at (0,-.90) {$\vdots$};
        \coordinate (r) at (0,-1.25);
        \draw[focus] (x)--(r)--(y);
        \node[vertex,label={[text=blue!70!black]below:$r$}] at (r) {};
        \foreach \sgn/\endpt in {-1/x,1/y}{
          \foreach \h in {-.34,0,.72}{
            \coordinate (v) at ({\sgn*(.925+.866*\h)},{1.60+.5*\h});
            \draw (\endpt)--(v)--(z);
            \node[vertex] at (v) {};
          }
          \node[rotate={30*\sgn}] at ({\sgn*1.24},1.78) {$\cdots$};
        }
      \else
        \foreach \a/\b in {x/z,z/y}{
          \foreach \angle in {-15,0,39}
            \draw (\a) to[bend left=\angle] (\b);
          \path (\a) to[bend left=20] node[midway,sloped,font=\scriptsize,inner sep=0pt,rotate=90] {$\cdots$} (\b);
        }
        \foreach \depth in {.40,.83}
          \draw (x) .. controls (-1,-\depth) and (1,-\depth) .. (y);
        \node[font=\scriptsize] at (0,-.90) {$\vdots$};
        \draw[focus] (x) .. controls (-1,-1.84) and (1,-1.84) ..
          node[midway,below,text=blue!70!black] {$e_r$} (y);
      \fi
      \node at (-2.00,2.14) {$m$};
      \node at (2.00,2.14) {$m$};
      \node at (1.02,-1.48) {$m-1$};
      \node[branch,label=left:$x$] at (x) {};
      \node[branch,label=right:$y$] at (y) {};
      \ifnum\panel=1
        \node[circle,draw,fill=white,inner sep=0pt,minimum size=5pt,label=above:$z$] at (z) {};
      \else
        \node[branch,label=above:$z$] at (z) {};
      \fi
    \end{scope}
  }
\end{tikzpicture}
\caption{Wegner's construction for $\Delta=2m$ (left, see also~\cite[Figure~1]{HvdHMR}) and its core multigraph $H$ (right). The black vertices on the left form a clique of order $3m+1$ in $G^2$. The blue path $xry$ corresponds to $e_r$.}
\label{fig:wegner-example}
\end{figure}
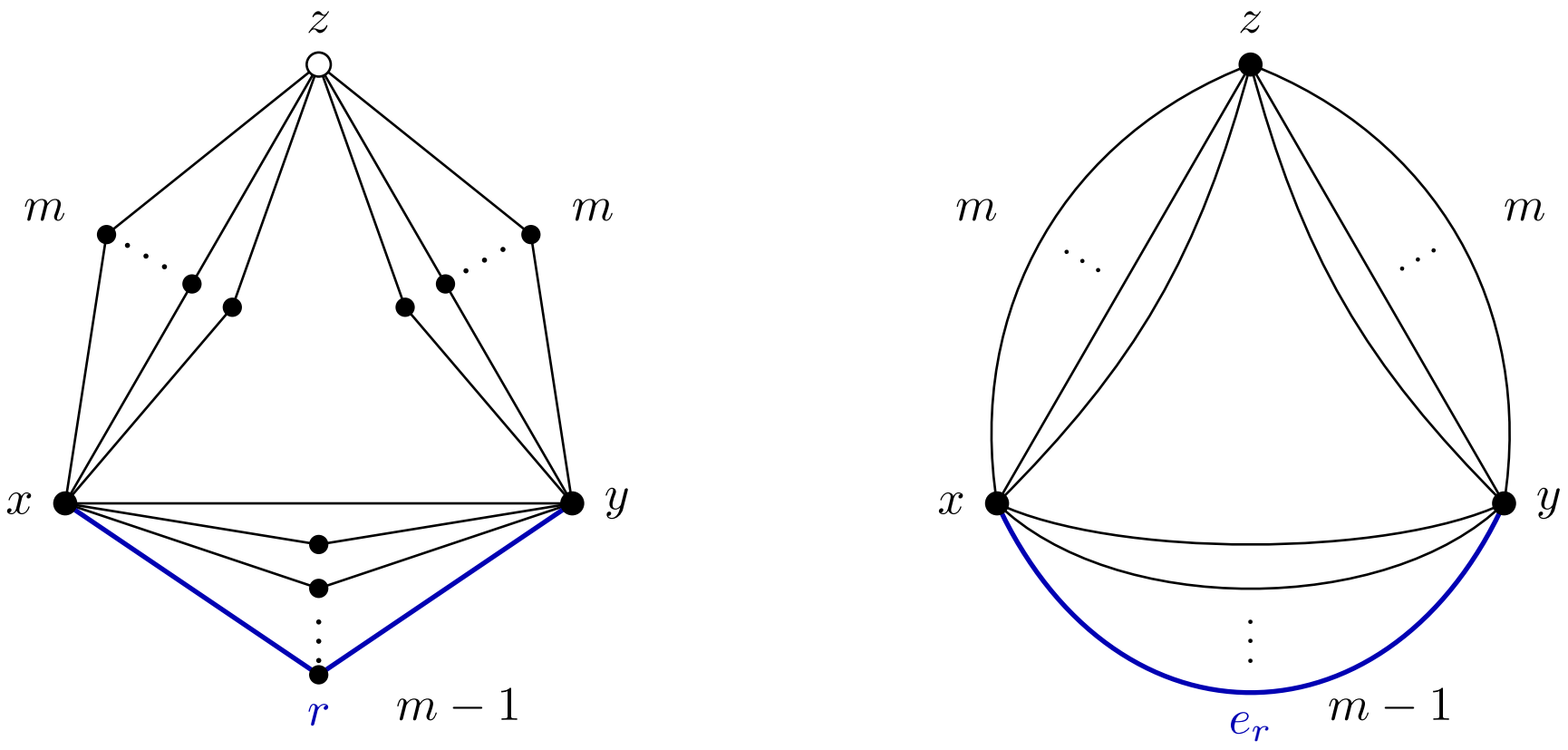

\Cref{conj:wegner} is commonly known as Wegner's conjecture.\footnote{Throughout the remainder of the paper, Wegner's conjecture refers to \cref{conj:wegner}.} Wegner's construction~\cite{wegner1977} shows that the bound is sharp for every $\Delta\ge8$. \Cref{fig:wegner-example} illustrates the construction for even $\Delta$.

Wegner's conjecture holds for $\Delta=3$, as proved independently by Thomassen~\cite{thomassen2018} and by Hartke, Jahanbekam and Thomas~\cite{hartke2016}. For $\Delta=4$, Bousquet, Deschamps, De Meyer and Pierron~\cite{bousquet2022} proved that $\chi(G^2)\le12$. The bound of nine colours remains open.

Van den Heuvel and McGuinness~\cite{heuvelmcguinness2003} proved the linear bound $\chi(G^2)\le2\Delta+25$. Deniz~\cite{deniz27} reduced this to $2\Delta+7$, and Yu and Chen~\cite{yuchen2026} obtained $2\Delta+6$ for $\Delta\ge8$. For sufficiently large $\Delta$, Agnarsson and Halld\'orsson~\cite{agnarssonhalldorsson2003} and, independently, Borodin, Broersma, Glebov and van den Heuvel~\cite[Corollary~5]{borodin2001} obtained $\lceil9\Delta/5\rceil+1$. Molloy and Salavatipour~\cite{molloysalavatipour2005} proved that $\chi(G^2)\le\lceil5\Delta/3\rceil+78$, with the additive constant reduced to $25$ for $\Delta\ge241$.

Havet, van den Heuvel, McDiarmid and Reed~\cite{HvdHMR-short} obtained the conjectured leading coefficient, proving that $\chi(G^2)\le(3/2+o(1))\Delta$ as $\Delta\to\infty$, even for list colouring. For the clique number, Amini, Esperet and van den Heuvel~\cite{AEvdH} proved that $\omega(G^2)\le3\Delta/2+O(1)$. Cranston~\cite{cranston2024} sharpened this to $\omega(G^2)\le\lfloor3\Delta/2\rfloor+1$ for $\Delta\ge36$.

We prove that Wegner's conjecture holds for sufficiently large maximum degrees.

\begin{theorem}\label{thm:main}
There is an integer $D_0$ such that, for every integer $D\ge D_0$, every planar graph $G$ with $\Delta(G)\le D$ satisfies
\[
\chi(G^2)\le\Bigl\lfloor\frac{3D}{2}\Bigr\rfloor+1.
\]
\end{theorem}

Taking $D=\Delta(G)$ gives the bound in \cref{conj:wegner} whenever $\Delta(G)\ge D_0$. We make no attempt to optimise $D_0$.

We now sketch the proof of \cref{thm:main}. Following the framework of Havet, van den Heuvel, McDiarmid and Reed~\cite{HvdHMR}, we reduce the problem of extending a partial colouring of $G^2$ to colouring the edges of an auxiliary multigraph, where each edge has a list of available colours. We handle dense triangles separately and then find a submultigraph in which we can choose a colour from each edge's list so that edges sharing an endpoint receive different colours. This extends the partial colouring.

The main difficulty is to carry out the edge-colouring step with only $\lfloor3D/2\rfloor+1$ colours. The asymptotic bound of Havet, van den Heuvel, McDiarmid and Reed~\cite{HvdHMR-short} allows $(3/2+\eps)D$ colours for every fixed $\eps>0$ and all sufficiently large $D$. Amini, Esperet and van den Heuvel~\cite{AEvdH} strengthened the structural part of the argument, but the final edge-colouring step still relied on the extra $\eps D$ colours. By treating dense triangles separately, we can choose a submultigraph on which this step works with only $\lfloor3D/2\rfloor+1$ colours.

The paper is organised as follows. In \cref{sec:prelim} we introduce the notation and preliminary results. In \cref{sec:assembly} we state four lemmas and use them, together with Kahn's theorem, to prove \cref{thm:main}. We deduce the structural reduction in \cref{sec:reduction} and prove the three remaining lemmas in Sections~\ref{sec:triangle}--\ref{sec:margin}. In \cref{sec:final} we prove upper bounds for squares of graphs excluding a complete or a balanced complete bipartite minor and conjecture their leading constants.

\section{Preliminaries}\label{sec:prelim}

\subsection{Notation}\label{sec:notation}

All graphs and multigraphs are finite and loopless. Only multigraphs may have parallel edges, which we count with multiplicity in degrees and edge counts. For distinct vertices $u,v$ of a multigraph $H$, let $m_H(u,v)$ denote the number of edges between them. We write $N_H(v)$ for the set of distinct neighbours of $v$, so $d_H(v)=\sum_{u\in N_H(v)}m_H(u,v)$. For $X\subseteq V(H)$, we write $\overline X=V(H)\setminus X$ and $e_H(X)$ for the number of edges with both endpoints in $X$. For disjoint sets $X,Y\subseteq V(H)$, we write $e_H(X,Y)$ for the number of edges with one endpoint in $X$ and the other in $Y$.

For a graph or multigraph $G$ and $S\subseteq V(G)$, let $G[S]$ denote the subgraph induced by $S$, and write $G-S=G[V(G)\setminus S]$. In particular, $G^2-R$ is obtained by first taking the square of $G$ and then deleting $R$. The line graph $L(H)$ of a multigraph $H$ has vertex set $E(H)$, with two distinct edges adjacent in $L(H)$ precisely when they share an endpoint. In particular, parallel edges are adjacent in $L(H)$.

We write $\alpha\ll\beta$ to mean that there is a positive increasing function $f:(0,1]\to\R$ such that the statement in question holds whenever $\alpha\le f(\beta)$. Where there are several constants in a hierarchy, they are chosen from right to left. For $\ell\in\N$, we write $[\ell]=\{1,\dots,\ell\}$.

A matching in a multigraph $H$ is a set of pairwise vertex-disjoint edges. The incidence vector of a matching $M$ has one coordinate for each edge of $H$, equal to $1$ on $M$ and $0$ elsewhere. The \emph{matching polytope} $\MP(H)$ is the convex hull of the incidence vectors of all matchings in $H$. Edmonds gave the following characterisation of the matching polytope.

\begin{theorem}[{Edmonds~\cite[Theorem~(P)]{edmonds1965}}]\label{thm:edmonds}
Let $H$ be a multigraph. A vector $x\in\R^{E(H)}$ with nonnegative coordinates belongs to $\MP(H)$ if and only if
\begin{align*}
\sum_{e\ni v}x_e&\le1&&\text{for every }v\in V(H),\text{ and}\\
\sum_{e\in E(H[X])}x_e&\le\frac{|X|-1}{2}&&\text{for every }X\subseteq V(H)\text{ of odd size at least }3.
\end{align*}
\end{theorem}

For $0<\delta<1$, multiplying the right-hand sides of Edmonds' inequalities by $1-\delta$ gives a characterisation of $(1-\delta)\MP(H)$. We call the margin $\delta$ \emph{fixed} if it is independent of the bound $D$ on the maximum degree.

\subsection{Removable vertices and cores}\label{sec:cores}

Our strategy is to choose a suitable set $R$ of vertices, colour $G^2-R$, and then extend the colouring to $R$. We introduce the definitions and record a few basic properties needed for this argument.
Throughout, $D$ is an upper bound on the maximum degree of the graphs we consider. A vertex of a graph $G$ is \emph{removable} if it has degree at most $D^{1/4}$ and at most two of its neighbours have degree at least $D^{1/4}$. The following lemma of Havet, van den Heuvel, McDiarmid and Reed allows us to colour the remaining vertices by considering a smaller planar graph.

\begin{lemma}[{\cite[Lemma~3.1]{HvdHMR}}]\label{lem:removable}
Let $G$ be a planar graph with $\Delta(G)\le D$, and let $R$ be a set of removable vertices of $G$. Then there is a planar graph $G_1$ with vertex set $V(G)\setminus R$ and $\Delta(G_1)\le D$ such that $G^2-R\subseteq G_1^2$.
\end{lemma}

We will colour a suitable set $R$ by edge-colouring an auxiliary multigraph. Our reduction follows the approach of Havet, van den Heuvel, McDiarmid and Reed~\cite{HvdHMR}.

Let $R$ and $X$ be disjoint subsets of $V(G)$. We call $R$ a \emph{core with branch set $X$} if every $r\in R$ has degree at most four in $G$ and exactly two neighbours in $X$, with all its remaining neighbours of degree at most four in $G$. We also require that every vertex of $X$ has a neighbour in $R$. For each $r\in R$, write $N_G(r)\cap X=\{u_r,v_r\}$ and call $u_r$ and $v_r$ the \emph{branch vertices} of $r$.

We associate with $(R,X)$ the multigraph $H$ with vertex set $V(H)=X$ and edge set $E(H)=\{e_r=u_rv_r:r\in R\}$. If distinct edges $e_r$ and $e_s$ share an endpoint in $H$, then $r$ and $s$ have a common neighbour in $G$. Thus, identifying each $e_r$ with $r$, we have $L(H)\subseteq G^2[R]$. We call $R$ a core for $H$ in $G$. If $H'$ is a submultigraph of $H$ with no isolated vertices, then the set $R'=\{r\in R:e_r\in E(H')\}$ is a core for $H'$ in $G$. We call $R'$ the core of $H'$ in $R$.

We record some basic properties of cores.

\begin{lemma}\label{lem:core}
Let $1/D\ll1$, and let $G$ be a graph with $\Delta(G)\le D$. Let $R$ be a core in $G$ with branch set $X$, and let $H$ be the multigraph associated with $(R,X)$. Then the following hold.
\begin{props}
\item\label{core:removable} Every vertex of $R$ is removable.
\item\label{core:W} For every $r\in R$, at most ten neighbours of $r$ in $G^2$ lie outside $N_G(u_r)\cup N_G(v_r)$.
\item\label{core:line} For every $v\in X$, we have $d_G(v)=d_H(v)+d_{G-R}(v)$.
\end{props}
\end{lemma}

\begin{proof}
Since $D^{1/4}>4$, \ref{core:removable} follows from the definitions of a core and a removable vertex. For \ref{core:W}, fix $r\in R$ and let $Y=N_G(r)\setminus\{u_r,v_r\}$. Then $|Y|\le2$ and $d_G(y)\le4$ for every $y\in Y$. Every neighbour of $r$ in $G^2$ outside $N_G(u_r)\cup N_G(v_r)$ is either $u_r$ or $v_r$, or belongs to $\{y\}\cup(N_G(y)\setminus\{r\})$ for some $y\in Y$. The number of such vertices is therefore at most
\[
2+\sum_{y\in Y}d_G(y)\le2+2\cdot4=10.
\]

For \ref{core:line}, fix $v\in X$. The map $r\mapsto e_r$ is a bijection from $N_G(v)\cap R$ to the edges of $H$ incident with $v$, so $|N_G(v)\cap R|=d_H(v)$.

\end{proof}

\section{Proof of Theorem~\ref{thm:main}}\label{sec:assembly}

We consider a minimal counterexample and use the structural lemma of Amini, Esperet and van den Heuvel~\cite[Lemma~2.4]{AEvdH} to find a core. After restricting to a suitable subcore, we colour the remaining vertices by minimality and extend the colouring using Kahn's list edge-colouring theorem. Section~\ref{sec:five} states the results needed for this argument, and Section~\ref{sec:proof-main} combines them to prove Theorem~\ref{thm:main}. The proofs of the lemmas are given in Sections~\ref{sec:reduction}--\ref{sec:margin}.

\subsection{Main lemmas}\label{sec:five}

Fix $D\in\N$ and let $k=\lfloor3D/2\rfloor+1$. A \emph{minimal counterexample} is a planar graph $G$ with $\Delta(G)\le D$ and $\chi(G^2)>k$, chosen to have as few vertices as possible. By \cref{lem:removable} and minimality, every removable vertex of a minimal counterexample has degree at least $k$ in $G^2$, since a vertex with at most $k-1$ neighbours in $G^2$ could be coloured last. The following consequence of~\cite[Lemma~2.4]{AEvdH} provides a core under this condition.

\begin{restatable}[Structural reduction]{lemma}{reductionlemma}\label{lem:reduction}
Let $1/D\ll1$ with $D\in\N$. Let $G$ be a nonempty planar graph with $\Delta(G)\le D$, and suppose that $G$ has no removable vertex $x$ with $d_{G^2}(x)<3D/2$. Then $G$ contains a nonempty core $R_0$ with branch set $X_0$ such that the multigraph $H_0$ associated with $(R_0,X_0)$ is planar and the following hold.
\begin{props}
\item\label{reduction:degree} $d_G(v)\ge D/3$ for every $v\in V(H_0)$.
\item\label{reduction:cut} For every $S\subseteq V(H_0)$,
\[
\sum_{v\in S}d_{G-R_0}(v)\le e_{H_0}(S,\overline S)+132|S|.
\]
\item\label{reduction:line} $G^2[R_0]=L(H_0)$.
\end{props}
\end{restatable}

In a minimal counterexample, no three vertices of the multigraph $H_0$ given by \cref{lem:reduction} span more than $7D/5$ edges.

\begin{restatable}[Dense triangles]{lemma}{trianglelemma}\label{lem:triangle}
Let $1/D\ll1$ with $D\in\N$, and let $G$ be a minimal counterexample. Let $R$ be a core in $G$ with branch set $X$, and let $H$ be the multigraph associated with $(R,X)$. If $|X|=3$, then $|E(H)|\le7D/5$.
\end{restatable}

We next obtain a submultigraph of $H_0$ with a bounded number of distinct neighbours at each vertex. The following lemma shows that, after also deleting some vertices, we can retain at least one edge and a cut inequality with a controlled error.

\begin{restatable}[Restricting the core]{lemma}{scalelemma}\label{lem:scale}
Let $1/D\ll1/q_0\ll\eps\ll1$. Let $G$ be a planar graph with $\Delta(G)\le D$, and let $R_0$ be a nonempty core in $G$ with branch set $X_0$. Let $H_0$ be the multigraph associated with $(R_0,X_0)$. Suppose that $d_G(v)\ge D/3$ for every $v\in V(H_0)$ and
\[
\sum_{v\in V(H_0)}d_{G-R_0}(v)\le132|V(H_0)|.
\]
Then there are $q\in[1,q_0]$ and a submultigraph $H\subseteq H_0$ with at least one edge and no isolated vertices. Let $R\subseteq R_0$ be the core of $H$ in $R_0$, with branch set $V(H)$. Then the following hold.
\begin{props}
\item\label{scale:neighbours} Every vertex of $H$ has at most $q$ distinct neighbours.
\item\label{scale:cut} For every $S\subseteq V(H)$,
\[
\sum_{v\in S}d_{G-R}(v)\le e_H(S,\overline S)+\frac{\eps D}{q}|S|.
\]
\end{props}
\end{restatable}

After colouring $G^2-R$, the available colours at the vertices of $R$ give edge lists on $H$. The following lemma provides the bound on the matching polytope needed to apply Kahn's theorem to these lists.

\begin{restatable}[A margin in the matching polytope]{lemma}{marginlemma}\label{lem:margin}
Let $1/D\ll1/q_0\ll\eps\ll c\ll1$ and $1\le q\le q_0$. Let $G$ be a planar graph with $\Delta(G)\le D$. Let $R$ be a core in $G$ with branch set $X$, and let $H$ be the multigraph associated with $(R,X)$. Suppose that $d_G(v)\ge D/3$ for every $v\in X$ and that the following hold.
\begin{props}
\item\label{margin:neighbours} Every vertex of $H$ has at most $q$ distinct neighbours.
\item\label{margin:triples} Every set of three vertices of $H$ spans at most $7D/5$ edges.
\item\label{margin:cut} For every $S\subseteq V(H)$,
\[
\sum_{v\in S}d_{G-R}(v)\le e_H(S,\overline S)+\frac{\eps D}{q}|S|.
\]
\end{props}
For each edge $e=uv$ of $H$, let
\[
\ell_e=\left\lceil\frac{3D}{2}-d_{G-R}(u)-d_{G-R}(v)-10\right\rceil.
\]
Then $\ell_e\ge1$ for every $e\in E(H)$, and $(1/\ell_e)_{e\in E(H)}\in(1-c/q)\MP(H)$.
\end{restatable}

To obtain a proper edge-colouring from the bound on the matching polytope in Lemma~\ref{lem:margin}, we use the following form of Kahn's list edge-colouring theorem. Amini, Esperet and van den Heuvel derive this formulation from Kahn's argument in Section~6 of~\cite{AEvdH}.

\begin{theorem}[{Kahn~\cite{kahn2000}, in the form of Amini, Esperet and van den Heuvel~\cite[Theorem~2.11]{AEvdH}}]\label{thm:kahn-list}
Let $\delta\in(0,1)$ and $\nu>0$, and suppose that $1/D\ll\delta,\nu$. Let $H$ be a finite loopless multigraph, possibly with parallel edges, with $\Delta(H)\le D$. Assign to each edge $e\in E(H)$ a finite set $L(e)$ of colours. Suppose that
\[
|L(e)|\ge\nu D\quad\text{for every }e\in E(H),
\qquad
\left(\frac1{|L(e)|}\right)_{e\in E(H)}\in(1-\delta)\MP(H).
\]
Then there is a map $\varphi:E(H)\to\bigcup_{e\in E(H)}L(e)$ such that $\varphi(e)\in L(e)$ for every edge $e$, and $\varphi(e)\neq\varphi(f)$ whenever distinct edges $e,f$ share an endpoint.
\end{theorem}

\begin{remark}
The cut error in \cite[Lemma~3.3]{HvdHMR} is $O(D^{9/10}|S|)$. This improves to $O(|S|)$ in \cite[Lemma~2.4]{AEvdH}. By excluding dense triangles and restricting the core, we obtain the margin in the matching polytope required by \cref{thm:kahn-list} with $\lfloor3D/2\rfloor+1$ colours.
\end{remark}

\subsection{Proof of Theorem~\ref{thm:main}}\label{sec:proof-main}

\begin{lateproof}{Theorem~\ref{thm:main}}
We choose our parameters according to the hierarchy
\[
1/D_0\ll\delta_*\ll1/q_0\ll\eps\ll c\ll1.
\]

Fix an integer $D\ge D_0$ and let $k=\lfloor3D/2\rfloor+1$. Suppose, for a contradiction, that $G$ is a minimal counterexample. By \cref{lem:reduction}, $G$ contains a nonempty core $R_0$ with branch set $X_0$. Let $H_0$ be the planar multigraph associated with $(R_0,X_0)$. We have $d_G(v)\ge D/3$ for every $v\in X_0$. Taking $S=X_0$ in the cut inequality of \cref{lem:reduction} gives
\begin{equation}\label{eq:H0-cut}
\sum_{v\in X_0}d_{G-R_0}(v)\le132|X_0|.
\end{equation}
Let $T\subseteq X_0$ with $|T|=3$. If $H_0[T]$ has an isolated vertex, then $T$ spans at most $D$ edges, since $\Delta(H_0)\le D$. Otherwise, let $R_T$ be the core of $H_0[T]$ in $R_0$. Its branch set is $T$, so \cref{lem:triangle} gives $e_{H_0}(T)\le7D/5$.

The hypotheses of \cref{lem:scale} hold by the degree bound and \eqref{eq:H0-cut}. By \cref{lem:scale}, we may choose $q\in[1,q_0]$ and a submultigraph $H\subseteq H_0$ with at least one edge and no isolated vertices. Let $R$ be the core of $H$ in $R_0$, with branch set $X=V(H)$. Then \ref{scale:neighbours} and \ref{scale:cut} hold. Since $G^2[R_0]=L(H_0)$ by \cref{lem:reduction}, taking the induced subgraphs on $R$ and the corresponding edge set $E(H)$ gives $G^2[R]=L(H)$. Notice that every vertex of $R$ is removable by \cref{lem:core}\ref{core:removable}. By \cref{lem:removable} and minimality, $G^2-R$ has a proper colouring $\varphi$ with colours from $[k]$.

We apply \cref{lem:margin} to $(R,X)$. Conditions \ref{margin:neighbours} and \ref{margin:cut} follow from \cref{lem:scale}, and \ref{margin:triples} is inherited from $H_0$. Since $X\subseteq X_0$, we have $d_G(v)\ge D/3$ for every $v\in X$. For each edge $e=uv$ of $H$, let $\ell_e=\lceil3D/2-d_{G-R}(u)-d_{G-R}(v)-10\rceil$. The lemma gives
\[
(1/\ell_e)_{e\in E(H)}\in(1-c/q)\MP(H)\subseteq(1-\delta_*)\MP(H),
\]
where the inclusion holds as $\MP(H)$ is convex and contains $0$, and $c/q\ge c/q_0\ge\delta_*$ by the parameter hierarchy.

Taking $S=\{v\}$ in \ref{margin:cut} and using \cref{lem:core}\ref{core:line} gives $2d_{G-R}(v)\le D+\eps D/q$ for every $v\in V(H)$. Since $10\le\eps D/q$ and $q\ge1$, it follows that
\[
\frac D3\le\frac D2-\frac{\eps D}{q}-10\le\ell_e\le\Bigl\lceil\frac{3D}2\Bigr\rceil\le2D\qquad\text{for every }e\in E(H).
\]

Finally, we extend $\varphi$ to $G^2$. For each $e=uv\in E(H)$, let $r\in R$ be its corresponding vertex. By \cref{lem:core}\ref{core:W}, at most ten neighbours of $r$ in $G^2-R$ lie outside $(N_G(u)\setminus R)\cup(N_G(v)\setminus R)$. These two sets have sizes $d_{G-R}(u)$ and $d_{G-R}(v)$, respectively. Let $A(e)$ be the set of colours in $[k]$ which $\varphi$ uses on no neighbour of $r$ in $G^2-R$. As $k\ge\lceil3D/2\rceil$,
\[
|A(e)|\ge k-d_{G-R}(u)-d_{G-R}(v)-10\ge\ell_e.
\]
Choose a set $L(e)\subseteq A(e)$ of $\ell_e$ colours for each $e\in E(H)$. We have $\Delta(H)\le D$, $|L(e)|=\ell_e\ge D/3$ and $(1/\ell_e)_{e\in E(H)}\in(1-\delta_*)\MP(H)$. Applying \cref{thm:kahn-list} with $\delta=\delta_*$ and $\nu=1/3$ gives a proper list edge-colouring of $H$. Under the core correspondence, this is a proper colouring of $G^2[R]=L(H)$, and each core vertex receives an available colour. Together with $\varphi$, this is a proper colouring of $G^2$ with colours from $[k]$, a contradiction.

Thus, for every $D\ge D_0$, the square of every planar graph $G$ with $\Delta(G)\le D$ has a proper $k$-colouring, as required.
\end{lateproof}

\section{Proof of Lemma~\ref{lem:reduction}}\label{sec:reduction}

For an integer $\zeta$, a pair $(X,R)$ of disjoint, possibly empty subsets of $V(G)$ is a \emph{special $\zeta$-pair} if every vertex of $X$ has degree at least $\zeta+1$, and each $r\in R$ has degree four, exactly two neighbours $u_r,v_r\in X$, and two other neighbours of degree four. For $S\subseteq X$, let $R_S=\{r\in R:u_r,v_r\in S\}$. The pair is \emph{very special} if $\{u_r,v_r\}=\{u_{r'},v_{r'}\}$ whenever $r,r'\in R$ are adjacent or have a common neighbour outside $X$.

The following result is stated for compact surfaces without boundary; $\chi(\mathcal S)$ denotes the Euler characteristic of $\mathcal S$. We express its final inequality as a sum of degrees.

\begin{lemma}[{\cite[Lemma~2.4]{AEvdH}}]\label{lem:amini-structure}
Let $\mathcal S$ be a fixed surface and put $\zeta_{\mathcal S}^*=132(3-\chi(\mathcal S))$. Let $G$ be a graph that is edge-maximal with respect to being embeddable in $\mathcal S$. Then at least one of the following holds.
\begin{props}
\item\label{amini:bounded} Every vertex of $G$ has degree at most $\zeta_{\mathcal S}^*$.
\item\label{amini:vertex} There is a vertex of degree at most five with at most one neighbour of degree greater than $\zeta_{\mathcal S}^*$.
\item\label{amini:pair} There is a very special $\zeta_{\mathcal S}^*$-pair $(X,R)$ with $X,R\ne\emptyset$ such that, for every nonempty $S\subseteq X$,
\[
\sum_{v\in S}d_{G-R}(v)\le e_G(S,R\setminus R_S)+\zeta_{\mathcal S}^*|S|.
\]
\end{props}
\end{lemma}

We apply the structural lemma to a planar augmentation, then transfer its core back to the original graph.

\begin{lateproof}{Lemma~\ref{lem:reduction}}
We may assume that $D^{1/4}>132$. Extend $G$ to an edge-maximal simple planar graph $\widehat G$ on the same vertex set. Apply \cref{lem:amini-structure} on the sphere, where $\zeta^*=132(3-2)=132$.

In case \ref{amini:bounded}, every vertex of $G$ has degree at most $132$. Each is removable and has square degree at most $132^2<3D/2$, a contradiction. In case \ref{amini:vertex}, there is a vertex $v$ with $d_{\widehat G}(v)\le5$ and at most one neighbour of degree greater than $132$ in $\widehat G$. In $G$, this vertex is removable and satisfies
\[
d_{G^2}(v)\le\sum_{u\in N_G(v)}d_G(u)\le D+4\cdot132<3D/2,
\]
again a contradiction.

Thus \ref{amini:pair} gives a very special $132$-pair $(X,R_0)$ of nonempty disjoint sets in $\widehat G$. Every $r\in R_0$ is removable in $G$, since it has degree at most four and all its neighbours other than $u_r,v_r$ have degree at most four. If either $ru_r$ or $rv_r$ were absent from $G$, then $d_{G^2}(r)\le D+8<3D/2$, a contradiction. Hence both branch edges belong to $G$.

Let $X_0$ be the set of vertices in $X$ with a neighbour in $R_0$ in $G$. Then $R_0$ is a core in $G$ with branch set $X_0$. Let $H_0$ be the multigraph associated with $(R_0,X_0)$. The paths $u_r r v_r$, $r\in R_0$, form a subdivision of $H_0$ in $G$, so $H_0$ is planar. We now verify the three properties.

For \ref{reduction:degree}, suppose that some $v\in X_0$ has $d_G(v)<D/3$. By the choice of $X_0$, there is an $r\in R_0$ with $v\in\{u_r,v_r\}$. Then $d_{G^2}(r)<D+D/3+8<3D/2$, contradicting the assumption that $G$ has no such removable vertex.

For \ref{reduction:cut}, fix $S\subseteq X_0$ and put $R_S=\{r\in R_0:u_r,v_r\in S\}$. The inequality in \ref{amini:pair}, which also holds for $S=\emptyset$, gives
\[
\sum_{v\in S}d_{G-R_0}(v)
\le\sum_{v\in S}d_{\widehat G-R_0}(v)
\le e_{\widehat G}(S,R_0\setminus R_S)+132|S|
=e_{H_0}(S,X_0\setminus S)+132|S|.
\]
The final equality holds because each vertex of $R_0\setminus R_S$ with a neighbour in $S$ has exactly one branch vertex in $S$ and corresponds to an edge of $H_0$ crossing the cut.

For \ref{reduction:line}, two vertices of $R_0$ sharing a branch vertex are adjacent in $G^2$. Conversely, a path of length at most two in $G$ between vertices of $R_0$ is also such a path in $\widehat G$. If it has length two and its internal vertex lies in $X$, it belongs to $X_0$ and the corresponding edges of $H_0$ share that vertex. Otherwise, the very special property makes them parallel. Thus $G^2[R_0]=L(H_0)$.
\end{lateproof}

\section{Proof of Lemma~\ref{lem:triangle}}\label{sec:triangle}

Throughout this section, let $1/D\ll1$, let $k=\lfloor3D/2\rfloor+1$, and let $G$ be a minimal counterexample. Suppose, for a contradiction, that $T$ is a core in $G$ with branch set $\{a,b,c\}$. Let $H$ be the multigraph associated with $(T,\{a,b,c\})$, and suppose that $t=|T|>7D/5$. We fix a plane embedding of $G$ and use colours from $[k]$.

Any two vertices of $T$ share a branch neighbour, so they need distinct colours in $G^2$. We first choose a colouring of $G^2-T$ and keep its colours near the branch vertices. We then colour $T$ and adjust the remaining colours within the faces of the following plane graph.

Let $\widetilde G$ be the plane subgraph of $G$ with vertex set $\{a,b,c\}\cup T$ whose edges are the two edges from each vertex of $T$ to its branch vertices. For a face $F$ of $\widetilde G$, let $\partial F$ denote its boundary, let $V_{\mathrm{int}}(F)$ be the set of vertices of $G$ lying strictly inside $F$, and let $T(F)=T\cap V(\partial F)$. A face of length $\ell$ is called an $\ell$-face. To colour $T$, we will use the lengths of the faces and the number of faces incident with each vertex of $T$.

\begin{lemma}\label{clm:faces}
The plane graph $\widetilde G$ has exactly two $6$-faces, and every other face of $\widetilde G$ is a $4$-face. Every vertex of $T$ is incident with exactly two distinct faces.
\end{lemma}

\begin{proof}
Each pair of branch vertices has at least $t-D>1$ common neighbours in $T$, since at most $D$ vertices of $T$ are adjacent to the third branch vertex. After deleting any one vertex of $\widetilde G$, the remaining branch vertices are therefore still connected, and every remaining vertex of $T$ has a branch neighbour. Thus $\widetilde G$ is $2$-connected.

Each face boundary is a cycle alternating between branch vertices and vertices of $T$. As there are only three branch vertices, each face has length four or six. Each vertex of $T$ has degree two and hence lies on two distinct face boundaries, one on each side. By Euler's formula, $\widetilde G$ has $2t-(t+3)+2=t-1$ faces. If $s$ of these faces have length six, then counting each edge twice gives $4(t-1-s)+6s=4t$, so $s=2$. Thus exactly two faces are $6$-faces and all the others are $4$-faces, as required.
\end{proof}

\subsection{Choosing a colouring of $G^2-T$}\label{sec:outside}

For a proper colouring $\varphi$ of $G^2-T$ and $v\in\{a,b,c\}$, let
\[
C_v=\{\varphi(v)\}\cup\{\varphi(x):x\in N_G(v)\setminus T\}.
\]
For $i\in\{0,1\}$, let $C^{(i)}$ be the set of colours in $[k]$ that belong to exactly $i$ of the sets $C_a,C_b,C_c$. Let $C^{(\ge 2)}$ be the set of colours that belong to at least two of these sets.

\begin{lemma}\label{lem:outside}
There is a proper colouring $\varphi$ of $G^2-T$ with colours from $[k]$ for which $|C^{(\ge 2)}|\le k-t$.
\end{lemma}

\begin{proof}
For distinct $u,v\in\{a,b,c\}$, let $T_{uv}$ be the set of core vertices with branch vertices $u,v$, and put $\sigma=3D-2t$. Since $\sum_{v\in\{a,b,c\}}d_H(v)=2t$ and $d_H(v)\le D$, we have $0\le\sigma<D/5$. For distinct $u,v,w\in\{a,b,c\}$,
\begin{equation}\label{eq:triangle-counts}
|T_{uv}|=t-d_H(w)\ge t-D>2D/5>2\sigma.
\end{equation}
By \cref{lem:core}\ref{core:line},
\[
\sum_{v\in\{a,b,c\}}|N_G(v)\setminus T|
=\sum_{v\in\{a,b,c\}}\bigl(d_G(v)-d_H(v)\bigr)\le3D-2t=\sigma.
\]
By the definition of a core, the only branch neighbours of a vertex in $T_{uv}$ are $u$ and $v$.

By \cref{lem:core}\ref{core:removable}, every vertex of $T$ is removable. Applying \cref{lem:removable} and then minimality gives a proper colouring of $G^2-T$ with colours from $[k]$. For any such colouring $\varphi$, the definition of $C_v$ gives $|C_v|\le 1+|N_G(v)\setminus T|$. Each colour in $C^{(\ge 2)}$ is counted at least twice in $|C_a|+|C_b|+|C_c|$, so
\[
2|C^{(\ge 2)}|\le |C_a|+|C_b|+|C_c|\le 3+\sum_{v\in\{a,b,c\}}|N_G(v)\setminus T|\le\sigma+3.
\]
If $D$ is even, then $\sigma$ is even, and every such colouring satisfies
\[
|C^{(\ge 2)}|\le\left\lfloor\frac{\sigma+3}{2}\right\rfloor
=\frac\sigma2+1=k-t.
\]
This proves the lemma when $D$ is even.

Suppose now that $D$ is odd. The bound above gives only $|C^{(\ge 2)}|\le k-t+1$. Suppose first that one branch vertex, say $a$, is adjacent to both $b$ and $c$. Then $\varphi(a)$ belongs to all three sets $C_a,C_b,C_c$, so the first inequality above is strict and
\begin{equation}\label{eq:boundary-count}
|C^{(\ge 2)}|\le\left\lfloor\frac{\sigma+2}{2}\right\rfloor
=\left\lfloor\frac{3D}{2}\right\rfloor+1-t=k-t.
\end{equation}
It remains to consider the case where $G[\{a,b,c\}]$ has at most one edge. Without loss of generality, $a$ is adjacent to neither $b$ nor $c$.

\begin{claim}\label{clm:outside-core-vertex}
For every pair of distinct vertices $u,v\in\{a,b,c\}$, there is a vertex $r\in T_{uv}$ such that no neighbour of $r$ outside $T\cup\{u,v\}$ is adjacent to $u$ or $v$.
\end{claim}

\begin{claimproof}
Fix distinct $u,v\in\{a,b,c\}$. Since $|N_G(u)\setminus T|+|N_G(v)\setminus T|\le\sigma$, there are at most $\sigma$ vertices outside $T\cup\{u,v\}$ adjacent to $u$ or $v$. Each has at most two neighbours in $T_{uv}$, since three such neighbours, together with $u$, $v$ and that vertex, would form a copy of $K_{3,3}$, contrary to planarity. Thus at most $2\sigma$ vertices of $T_{uv}$ fail the required condition. Since $|T_{uv}|>2\sigma$ by \eqref{eq:triangle-counts}, the required vertex exists.
\end{claimproof}

For each $uv\in\{ab,ac,bc\}$, fix a vertex $r_{uv}$ as in \cref{clm:outside-core-vertex}. We distinguish two cases according to whether these chosen vertices have neighbours outside the core other than their branch vertices.

\medskip
\noindent\textbf{Case 1.} For some pair $u,v$, the chosen vertex $r=r_{uv}$ has a neighbour $x\notin T\cup\{u,v\}$.

We will contract $rx$ and apply minimality to obtain a colouring of $G^2-T$ with $|C^{(\ge 2)}|\le k-t$. Both $r$ and $x$ have degree at most $4$, and $x$ is adjacent to neither $u$ nor $v$. Moreover, $x$ is not the third branch vertex. Contract $rx$, retain the name $x$ for the resulting vertex, and remove parallel edges to obtain a simple planar graph $G'$. Clearly, $\Delta(G')\le D$. By minimality, there is a proper colouring $\psi$ of $(G')^2$ with colours from $[k]$.

Let $\varphi$ be the restriction of $\psi$ to $V(G)\setminus T$. Since $G^2-T\subseteq (G')^2$, $\varphi$ is a proper colouring of $G^2-T$. The sets $C_a,C_b,C_c$ and $C^{(\ge 2)}$ are defined using $\varphi$ and the neighbourhoods in the original graph $G$. After contracting $rx$ to $x$, the set $T'=(T\setminus\{r\})\cup\{x\}$ is a clique of size $t$ in $(G')^2$. It remains to show that the $t$ colours used by $\psi$ on $T'$ all lie outside $C^{(\ge 2)}$.

\begin{claim}\label{clm:contracted-core-colours}
Every colour used by $\psi$ on $T'$ lies outside $C^{(\ge 2)}$; that is, $C^{(\ge 2)}\cap\psi(T')=\varnothing$.
\end{claim}

\begin{claimproof}
Fix $r'\in T\setminus\{r\}$. For each branch neighbour $w$ of $r'$, the vertex $w$ and all vertices of $N_G(w)\setminus T$ are within distance two of $r'$ in $G'$. Hence $\psi(r')\notin C_w$ for either branch neighbour $w$.

Since $x$ is adjacent to neither $u$ nor $v$ in $G$ but to both in $G'$, the same argument gives $\psi(x)\notin C_u\cup C_v$. Every colour in $C^{(\ge 2)}$ belongs to the union of any two of $C_a,C_b,C_c$, so all colours on $T'$ lie outside $C^{(\ge 2)}$.
\end{claimproof}

Since $T'$ is a clique of order $t$ in $(G')^2$, \cref{clm:contracted-core-colours} gives $t\le k-|C^{(\ge 2)}|$. Thus $|C^{(\ge 2)}|\le k-t$, so $\varphi$ is the required proper colouring of $G^2-T$ with colours from $[k]$.

\medskip
\noindent\textbf{Case 2.} For every pair $u,v$, the chosen vertex $r_{uv}$ has no neighbours outside $T$ other than $u$ and $v$.

Replace the paths $ar_{ab}b$ and $ar_{ac}c$ by the edges $ab$ and $ac$, deleting $r_{ab}$ and $r_{ac}$, to obtain a graph $G'$. Clearly, $G'$ is simple and planar with $\Delta(G')\le D$. By minimality, $(G')^2$ has a proper colouring $\psi$ with colours from $[k]$. Let $\varphi$ be its restriction to $V(G)\setminus T$. This is a proper colouring of $G^2-T$, since $G^2-T\subseteq (G')^2$. The sets $C_a,C_b,C_c$ and $C^{(\ge 2)}$ are defined using $\varphi$ and the neighbourhoods in $G$.

\begin{claim}\label{clm:branch-colour}
The colour $\varphi(a)$ belongs to $C_a\setminus(C_b\cup C_c)$.
\end{claim}

\begin{claimproof}
By definition, $\varphi(a)\in C_a$. In $G'$, the vertex $a$ is adjacent to $b$ and within distance two of every vertex of $N_G(b)\setminus T$. None of these vertices is $a$, since $ab\notin E(G)$. As $\varphi$ is the restriction of the proper colouring $\psi$ of $(G')^2$, it follows that $\varphi(a)\notin C_b$. The same argument with $c$ gives $\varphi(a)\notin C_c$.
\end{claimproof}

By \cref{clm:branch-colour}, $\varphi(a)$ is counted once in $|C_a|+|C_b|+|C_c|$ and does not belong to $C^{(\ge 2)}$. Hence $2|C^{(\ge 2)}|<|C_a|+|C_b|+|C_c|\le\sigma+3$, giving \eqref{eq:boundary-count} for this colouring. This completes the proof of \cref{lem:outside}.
\end{proof}

\subsection{Colouring the core and the face interiors}\label{sec:completion}

\begin{lateproof}{Lemma~\ref{lem:triangle}}
Fix $\varphi$ as in \cref{lem:outside}. Then
\[
|C^{(0)}|+|C^{(1)}|=k-|C^{(\ge 2)}|\ge t.
\]
Let $C=C_a\cup C_b\cup C_c$. Then $|C|\le |C_a|+|C_b|+|C_c|\le\sigma+3<D/5+3$. Since $C^{(1)}\subseteq C$ and $C^{(0)}=[k]\setminus C$, it follows that
\[
|C^{(1)}|<D/5+3,\qquad |C^{(0)}|=k-|C|>3D/2-(D/5+3)=13D/10-3.
\]
Let $\mathcal F$ be the set of faces of $\widetilde G$. For each $F\in\mathcal F$, let $I_F$ consist of the colours on its boundary branch vertices and their neighbours in $V_{\mathrm{int}}(F)$ under $\varphi$. Let
\[
V_0=\{a,b,c\}\cup\bigcup_{F\in\mathcal F}\{x\in V_{\mathrm{int}}(F):\varphi(x)\in I_F\}.
\]
We start with the partial colouring $\varphi|_{V_0}$. Every neighbour of a branch vertex outside $T$ belongs to $V_0$, and $I_F\subseteq C$ for every face $F$.

\medskip
\noindent\textbf{Step 1. Colour the core.}
We go through $T_{ab}$, $T_{ac}$ and $T_{bc}$ in turn, taking the vertices of each set in any fixed order.
\begin{enumerate}[label=\textup{(\roman*)},leftmargin=*]
\item In each $T_{uv}$, consider in order the vertices $r$ for which neither $r$ nor any of its neighbours in $G[T]$ lies on a $6$-face. Give each in turn an unused colour from $C^{(1)}\cap C_w$, where $w$ is the third branch vertex, until all colours in this set have been used.
\item Take the remaining vertices of $T$ in the same order and give each an unused colour from $C^{(0)}$.
\end{enumerate}

We claim that (i) and (ii) give a proper $k$-colouring of $G^2[T\cup V_0]$ extending $\varphi|_{V_0}$. A vertex $r\in T$ may still receive the original colour $\varphi(x)$ of a vertex $x$ outside $T\cup V_0$ at distance at most two from $r$. In Step 2 we recolour the face interiors to extend the colouring to all of $G^2$, contradicting the choice of $G$.

In $T_{ab}$ we need one vertex for each colour in $C^{(1)}\cap C_c$. At most six core vertices lie on the two $6$-faces by \cref{clm:faces}, and each has at most two core neighbours. Thus at most $6+2\cdot6=18$ vertices are excluded in (i), leaving at least
\[
|T_{ab}|-18>2D/5-18>|C^{(1)}|\ge |C^{(1)}\cap C_c|
\]
choices by \eqref{eq:triangle-counts} and the bound on $|C^{(1)}|$ above. The same count applies to $T_{ac}$ and $T_{bc}$. Each colour in $C^{(1)}$ is used in exactly one of the three sets, so (ii) has $t-|C^{(1)}|\le |C^{(0)}|$ vertices left to colour.

The vertices of $T$ receive distinct colours. Since $\varphi(V_0)\subseteq C$, no colour used in (ii) appears on $V_0$. It remains to check the vertices coloured in (i). By symmetry, consider such a vertex $r\in T_{ab}$. Its colour belongs to $C_c\setminus(C_a\cup C_b)$. It suffices to show that $\varphi(x)\in C_a\cup C_b$ for every $x\in V_0$ within distance two of $r$.

If a shortest $r$--$x$ path meets $a$ or $b$, then $\varphi(x)\in C_a\cup C_b$ by definition. Otherwise the path stays in the closure of a face at $r$, unless it passes through a core neighbour $y$ of $r$. Both faces at $r$ are $4$-faces with branch vertices $a,b$, so any such $y$ belongs to $T_{ab}$. By (i), neither face at $y$ is a $6$-face, so both also have branch vertices $a,b$. Thus $x$ lies in the closure of a face $F$ with branch vertices $a,b$. Since $x\in V_0$, it follows that $\varphi(x)\in I_F\subseteq C_a\cup C_b$.

\medskip
\noindent\textbf{Step 2. Recolour the face interiors.}
Give each vertex outside $T$ its colour under $\varphi$. If this gives a proper colouring of $G^2$, we are done. Otherwise, by Step 1, some core vertex $r$ has the same colour $\alpha$ as a vertex $x\notin V_0$ inside a face $F$ at distance at most two from $r$. A shortest $x$--$r$ path has no internal branch vertex, since every neighbour of a branch vertex outside $T$ belongs to $V_0$.

For each face $F$, let $X_F$ consist of the vertices inside $F$ joined to $T$ by a path of length one or two with no internal branch vertex, and let $U_F$ consist of $T(F)$ and its neighbours in $G[T]$. The first boundary vertex on such a path is either its core endpoint or a neighbour of that endpoint in $T(F)$. Thus $x\in X_F$ and $r\in U_F$. For the current colouring $\psi$, let $J_F(\psi)=\psi(X_F)\setminus I_F$. Initially $\psi=\varphi$ outside $T$, so $\alpha\notin I_F$ and $\alpha\in J_F(\psi)$. Each exchange in $F$ uses two colours outside $I_F$. Thus the vertices of $V_0$ retain their colours, and no vertex of $V_{\mathrm{int}}(F)\setminus V_0$ acquires a colour in $I_F$. In particular, whenever a conflict occurs at $x\in X_F\setminus V_0$, its current colour belongs to $J_F(\psi)$. To resolve the conflict at $rx$, proceed as follows.

\begin{enumerate}[label=\textup{(\alph*)},leftmargin=*]
\item Choose $\beta\in C^{(0)}$ avoiding the colours on $U_F$, the colours in $J_F(\psi)$, and those in $J_{F'}(\psi)$ for every other face $F'$ sharing a core vertex with $F$.
\item Inside $F$, change every $\alpha$ to $\beta$ and every $\beta$ to $\alpha$ simultaneously.
\end{enumerate}

Each of the at most three vertices in $T(F)$ has at most two core neighbours, so $|U_F|\le9$. Every vertex of $X_F$ lies within two steps of $T(F)$ along a path avoiding branch vertices. From each $y\in T(F)$ there are at most two first neighbours on such paths, each giving at most four endpoints (itself and at most three others). Thus $|J_F(\psi)|\le |X_F|\le3\cdot2\cdot4=24$. Each $y\in T(F)$ lies on just one other face. Counting $\alpha\in\psi(U_F)\cap J_F(\psi)$ only once, (a) excludes at most $9+23+3\cdot24=104<|C^{(0)}|$ colours.

Two vertices inside $F$ that had different colours still have different colours after the exchange. Now let $z$ be a vertex whose colour changes, and let $y$ be a neighbour of $z$ in $G^2$ outside the interior of $F$. If $y$ is a branch vertex on the boundary of $F$, its colour lies in $I_F$ and differs from both $\alpha$ and $\beta$. If $F$ has only two branch vertices on its boundary, say $a,b$, a path of length two from $z$ to $c$ would need a common neighbour on the boundary. This neighbour cannot be $a$ or $b$, since $z\notin V_0$, and each core vertex on the boundary has branch neighbours $a,b$.

If $y\in T$, a shortest $z$--$y$ path has no internal branch vertex, so $z\in X_F$ and $y\in U_F$. If $y$ lies inside another face $F'$, a common neighbour of $z$ and $y$ must lie on both boundaries. It is a core vertex, so $z\in X_F$ and $y\in X_{F'}$. In both cases $z$ receives $\beta$, since $\beta$ was absent from $X_F$ before the exchange. By (a), $\beta$ was also absent from $U_F$ and from $J_{F'}(\psi)$ for every such $F'$. As $\beta\notin I_{F'}$, it was absent from $X_{F'}$ as well. Thus $y$ and $z$ have different colours.

After the exchange, $r$ and $x$ have different colours, so $G^2$ has fewer monochromatic edges than before. Repeating the exchange therefore gives, in finitely many steps, a proper $k$-colouring of $G^2$, contrary to the choice of $G$.
\end{lateproof}

\section{Proof of Lemma~\ref{lem:scale}}\label{sec:scale}

\begin{lateproof}{Lemma~\ref{lem:scale}}
We choose an integer $K$ according to the hierarchy
\[
1/D\ll1/q_0\ll1/K\ll\eps\ll1.
\]

Let $n=|V(H_0)|$. By \cref{lem:core}\ref{core:line} and the hypothesis on $R_0$, we have
\[
\sum_{v\in V(H_0)}\bigl(d_G(v)-d_{H_0}(v)\bigr)\le132n.
\]

Since $G$ contains a subdivision of $H_0$, the underlying simple graph of $H_0$ is planar and has at most $3n$ edges. For $j\in[K]$, let $I_j=[D/K^{j+1},D/K^j)$. Each adjacent pair has its multiplicity in at most one of these intervals, so some $I_j$ contains the multiplicities of at most $3n/K$ pairs. Fix such a $j$ and set $q=K^j$, $\mu=D/q$ and $\rho=\eps\mu$. Since $j\le K$, the hierarchy gives $q\le K^K\le q_0$.

Let $H_1$ be obtained from $H_0$ by deleting all edges between pairs of multiplicity less than $\mu$. Pairs with multiplicity in $I_j=[\mu/K,\mu)$ account for at most $3\mu n/K$ deleted edges. All other deleted edges come from pairs of positive multiplicity less than $\mu/K$, of which there are at most $3n$. Thus the total number $W$ of deleted edges satisfies
\[
W\le\frac{6\mu n}{K}\le\frac{\eps\mu n}{8},
\]
since $1/K\ll\eps$.

Each deleted edge reduces the sum of the degrees by two. Since $\mu\ge D/q_0$ and $132\le\eps\mu/4$, we have
\[
\sum_{v\in V(H_1)}\bigl(d_G(v)-d_{H_1}(v)\bigr)\le132n+2W\le\rho n.
\]
Consider the nonempty induced submultigraphs $H$ of $H_1$ satisfying
\[
\sum_{v\in V(H)}\bigl(d_G(v)-d_H(v)\bigr)\le\rho|V(H)|.
\]
The graph $H_1$ itself has $n$ vertices and satisfies this inequality by the preceding estimate. Choose such an $H$ with as few vertices as possible.
We claim that for every $S\subseteq V(H)$,
\[
\sum_{v\in S}\bigl(d_G(v)-d_H(v)\bigr)\le e_H(S,V(H)\setminus S)+\rho|S|.
\]
If the inequality fails, it does so for some nonempty proper subset $S$ of $V(H)$. Deleting $S$ reduces the sum of the degrees on $\overline S=V(H)\setminus S$ by $e_H(S,\overline S)$. Hence
\[
\begin{aligned}
\sum_{v\in\overline S}\bigl(d_G(v)-d_{H-S}(v)\bigr)
&=\sum_{v\in V(H)}\bigl(d_G(v)-d_H(v)\bigr)
  -\sum_{v\in S}\bigl(d_G(v)-d_H(v)\bigr)+e_H(S,\overline S)\\
&<\rho|V(H)|-\rho|S|=\rho|\overline S|,
\end{aligned}
\]
contrary to the choice of $H$.

If $v$ were isolated in $H$, taking $S=\{v\}$ in the claim would give $d_G(v)\le\rho<D/3$, contrary to hypothesis. Thus $H$ has no isolated vertices and has at least one edge. Let $R$ be the core of $H$ in $R_0$, with branch set $V(H)$. By \cref{lem:core}\ref{core:line}, $d_G(v)-d_H(v)=d_{G-R}(v)$ for every $v\in V(H)$, so the claim gives \ref{scale:cut}. Since $H$ is induced in $H_1$, each neighbour of $v$ in $H$ contributes at least $\mu$ to $d_H(v)$. Hence $v$ has at most $D/\mu=q$ distinct neighbours, giving \ref{scale:neighbours}.
\end{lateproof}

\section{Proof of Lemma~\ref{lem:margin}}\label{sec:margin}

We prove that the inclusion in the matching polytope obtained by Amini, Esperet and van den Heuvel~\cite[Lemma~2.12]{AEvdH} holds with a positive margin. Once $\ell_e\ge1$ for every edge, \cref{thm:edmonds} reduces the proof to the inequalities
\[
\sum_{e\ni u}\frac1{\ell_e}\le1-\frac cq,\qquad
\sum_{e\in E(H[U])}\frac1{\ell_e}\le\left(1-\frac cq\right)\frac{|U|-1}{2}
\]
for every vertex $u$ and every odd set $U\subseteq V(H)$ of size at least three. For the vertex inequalities we use the cut condition and the bound on the number of distinct neighbours. For odd sets, a weighted inequality gives the required margin when $|U|\ge5$. When $|U|=3$, the bound of $7D/5$ edges rules out equality.

It will be convenient to express \ref{margin:cut} in terms of the number of edges spanned by $S$. Substituting $e_H(S,\overline S)=\sum_{v\in S}d_H(v)-2e_H(S)$ gives the following equivalent condition.
\begin{enumerate}[label={\upshape\textbf{\boldmath\getrefnumber{margin:cut}$'$}},ref={\getrefnumber{margin:cut}\ensuremath{^{\prime}}},leftmargin=*]
\item\label{margin:cut-prime} For every $S\subseteq V(H)$,
\[
2e_H(S)\le\sum_{v\in S}\bigl(d_H(v)-d_{G-R}(v)\bigr)+\frac{\eps D}{q}|S|.
\]
\end{enumerate}

Applying \textbf{\boldmath\ref{margin:cut-prime}} to singletons lets us bound the contribution of each pair of vertices to the sums above.

\begin{claim}\label{clm:margin-pair}
We have $\ell_e\ge1$ for every $e\in E(H)$. For any two distinct vertices $u,v\in V(H)$,
\[
\sum_{e\in E(H[\{u,v\}])}\frac1{\ell_e}
\le\frac{m_H(u,v)}{3D/2-d_{G-R}(u)-d_{G-R}(v)-\eps D/q}.
\]
\end{claim}

\begin{claimproof}
Taking $S=\{v\}$ in \textbf{\boldmath\ref{margin:cut-prime}} gives $d_{G-R}(v)\le d_H(v)+\eps D/q$. By \cref{lem:core}\ref{core:line}, we have $d_H(v)+d_{G-R}(v)=d_G(v)\le D$. Hence $2d_{G-R}(v)\le D+\eps D/q$. As $10\le\eps D/q$, every edge $e=uv$ satisfies
\[
\ell_e\ge 3D/2-d_{G-R}(u)-d_{G-R}(v)-\eps D/q
\ge D/2-2\eps D/q>0.
\]
Thus $\ell_e\ge1$. The bound follows since there are $m_H(u,v)$ edges between $u$ and $v$.
\end{claimproof}

\subsection{Vertex inequalities}\label{sec:vertices}

\begin{lemma}\label{lem:vertex}
Under the hypotheses of \cref{lem:margin}, every $v\in V(H)$ satisfies
\[
\sum_{e\ni v}\frac1{\ell_e}<1-\frac1{40q}.
\]
\end{lemma}

\begin{proof}
Fix $v\in V(H)$. By the proof of \cref{clm:margin-pair}, every neighbour $u$ of $v$ satisfies $d_{G-R}(u)\le D/2+\eps D/(2q)$. Thus every edge at $v$ has list size at least
\[
L=D-d_{G-R}(v)-\frac{3\eps D}{2q},\qquad D/3<L\le D.
\]
Since $d_H(v)+d_{G-R}(v)=d_G(v)$, we have $d_H(v)-L=d_G(v)-D+3\eps D/(2q)$. If $d_G(v)\le3D/4$, then
\[
L-d_H(v)\ge D\left(\frac14-\frac{3\eps}{2q}\right)\ge\frac D8,
\]
since $q\ge1$ and $\eps\le1/12$. Using $L\le D$, we obtain
\[
\sum_{e\ni v}\frac1{\ell_e}\le\frac{d_H(v)}{L}
\le1-\frac{D}{8L}\le\frac78<1-\frac1{40q}.
\]

Suppose now that $d_G(v)>3D/4$. We show that many edges at $v$ have list size at least $L+D/(8q)$. Let $S$ consist of the neighbours $u$ of $v$ with $d_{G-R}(u)\ge D/2-D/(8q)$. For $u\in S$, we have $d_H(u)-d_{G-R}(u)\le D-2d_{G-R}(u)\le D/(4q)$. Applying \textbf{\boldmath\ref{margin:cut-prime}} to $\{v\}\cup S$ and using $|S|\le q$ by \ref{margin:neighbours}, we obtain
\[
2e_H(\{v\},S)
\le d_H(v)-d_{G-R}(v)+\frac{D}{4q}|S|+\frac{\eps D}{q}(1+|S|)
\le d_H(v)-d_{G-R}(v)+D/4+2\eps D.
\]
Hence the number $t$ of edges from $v$ to neighbours outside $S$ satisfies
\[
t=d_H(v)-e_H(\{v\},S)\ge\frac{d_G(v)}2-\frac D8-\eps D
>\left(\frac14-\eps\right)D>\frac{6D}{25}.
\]
For each such edge $e=uv$, substituting $d_{G-R}(u)<D/2-D/(8q)$ in the lower bound for $\ell_e$ from the proof of \cref{clm:margin-pair} gives $\ell_e\ge L+D/(8q)$. Summing over the two groups of edges gives
\[
\sum_{e\ni v}\frac1{\ell_e}
\le\frac{d_H(v)-t}{L}+\frac{t}{L+D/(8q)}
=\frac{d_H(v)}{L}-\frac{tD}{8qL(L+D/(8q))}.
\]
Since $d_G(v)\le D$ and $L>D/3$, the first term is at most $1+5\eps/q$. Since $L\le D$ and $t>6D/25$, the subtracted term exceeds $2/(75q)$. The result follows from $2/75-5\eps>1/40$.
\end{proof}

Since $c\le1/40$, this proves the required vertex inequalities.

\subsection{Odd sets of size at least five}\label{sec:oddsets}

For an odd set $U$ of size $n\ge5$, we use the following weighted inequality to bound $\sum_{e\in E(H[U])}1/\ell_e$ by $n/3+O(\eps n)$.

\begin{lemma}\label{lem:oddsets}
Let $D>0$ and $\eta\ge0$. Let $F$ be a loopless multigraph on $n$ vertices, with a nonnegative weight $w(e)$ on each edge and a bound $b(v)\in[D/2,D]$ at each vertex. Suppose that
\[
\sum_{e\ni v}w(e)\le b(v)\qquad\text{for every }v\in V(F),
\]
and that the total edge weight satisfies
\[
\sum_{e\in E(F)}w(e)\le\sum_{v\in V(F)}\bigl(b(v)-D/2\bigr)+\frac{\eta Dn}{2}.
\]
Then
\begin{equation}\label{eq:weighted-bound}
\sum_{e=uv\in E(F)}\frac{w(e)}{b(u)+b(v)-D/2}\le\frac{(1+\eta)n}{3}.
\end{equation}
\end{lemma}

\begin{proof}
Write $d_w(v)=\sum_{e\ni v}w(e)$ and put $f(s)=1/(2s-D/2)$ for $D/2\le s\le D$. For each edge $e=uv$, convexity gives
\[
\frac{2}{b(u)+b(v)-D/2}
=2f\left(\frac{b(u)+b(v)}{2}\right)
\le f(b(u))+f(b(v)).
\]
Multiplying by $w(e)$, summing over the edges and collecting the terms at each vertex gives
\begin{align*}
2\sum_{e=uv\in E(F)}\frac{w(e)}{b(u)+b(v)-D/2}
&\le \sum_{e=uv\in E(F)}w(e)\bigl(f(b(u))+f(b(v))\bigr)\\
&=\sum_{v\in V(F)}f(b(v))\sum_{e\ni v}w(e)
=\sum_{v\in V(F)}f(b(v))d_w(v).
\end{align*}

Each difference $b(v)-d_w(v)$ is nonnegative, and the bound on the total edge weight gives
\begin{align*}
\sum_v\bigl(b(v)-d_w(v)\bigr)
&=\sum_v b(v)-2\sum_e w(e)\\
&\ge \sum_v b(v)-2\sum_v\bigl(b(v)-D/2\bigr)-\eta Dn\\
&=\sum_v\bigl(D-b(v)\bigr)-\eta Dn.
\end{align*}
Since $f(b(v))\ge f(D)=2/(3D)$, we can now subtract these nonnegative differences to obtain
\begin{align*}
\sum_v f(b(v))d_w(v)
&=\sum_v f(b(v))b(v)-\sum_v f(b(v))\bigl(b(v)-d_w(v)\bigr)\\
&\le\sum_v f(b(v))b(v)-\frac{2}{3D}\sum_v\bigl(b(v)-d_w(v)\bigr)\\
&\le\sum_v\left(f(b(v))b(v)-\frac{2(D-b(v))}{3D}\right)+\frac23\eta n.
\end{align*}

It remains to bound each summand by $2/3$. For $D/2\le s\le D$,
\[
\frac23-\left(sf(s)-\frac{2(D-s)}{3D}\right)
=\frac{4(D-s)(2s-D)}{3D(4s-D)}\ge0.
\]
Taking $s=b(v)$ and summing gives $\sum_v f(b(v))d_w(v)\le 2(1+\eta)n/3$. Dividing the bound on the sum over edges by two proves \eqref{eq:weighted-bound}.
\end{proof}

Fix an odd set $U\subseteq V(H)$ of size $n\ge5$. To apply \cref{lem:oddsets} to $H[U]$, set $w(e)=1$ for every $e\in E(H[U])$ and $b(v)=\max\{D-d_{G-R}(v),D/2\}$ for every $v\in U$. Then $d_w(v)=d_{H[U]}(v)\le d_H(v)\le D-d_{G-R}(v)\le b(v)\le D$. The total edge weight is $e_H(U)$, and \textbf{\boldmath\ref{margin:cut-prime}} gives
\[
2e_H(U)\le\sum_{v\in U}\bigl(d_H(v)-d_{G-R}(v)\bigr)+\frac{\eps D}{q}n
\le\sum_{v\in U}(2b(v)-D)+\eps Dn.
\]
Thus \eqref{eq:weighted-bound} holds with $\eta=\eps$.

By the proof of \cref{clm:margin-pair}, for each $v\in U$,
\[
0\le b(v)-\bigl(D-d_{G-R}(v)\bigr)
=\max\{0,d_{G-R}(v)-D/2\}\le\frac{\eps D}{2q}.
\]
For $e=uv\in E(H[U])$, we have $b(u)+b(v)-D/2\ge D/2$, so
\begin{align*}
\ell_e
&\ge \bigl(D-d_{G-R}(u)\bigr)+\bigl(D-d_{G-R}(v)\bigr)-D/2-\eps D/q\\
&\ge b(u)+b(v)-D/2-2\eps D/q\\
&\ge (1-4\eps)\bigl(b(u)+b(v)-D/2\bigr).
\end{align*}
Now \eqref{eq:weighted-bound} and $n/(n-1)\le5/4$ give
\begin{align*}
\frac2{n-1}\sum_{e\in E(H[U])}\frac1{\ell_e}
&\le\frac{2}{(n-1)(1-4\eps)}
     \sum_{e=uv\in E(H[U])}\frac1{b(u)+b(v)-D/2}\\
&\le\frac{2n}{3(n-1)}\frac{1+\eps}{1-4\eps}
\le\frac56\frac{1+\eps}{1-4\eps}<\frac9{10}\le1-\frac cq.
\end{align*}
This proves the required inequality for the odd set $U$.

\subsection{Sets of three vertices}\label{sec:triples}

For a set of three vertices, we use the cut inequalities and the bound of $7D/5$ on the number of edges to obtain a strict margin.

\begin{lemma}\label{lem:triples}
There is an absolute constant $\kappa>0$ with the following property. Let $D>0$. Give each edge $e$ of a triangle $T$ a nonnegative weight $w(e)$ and each vertex $v$ a bound $b(v)\in[D/2,D]$. Suppose that $\sum_{e\ni v}w(e)\le b(v)$ for every $v$ and that
\[
2\sum_{e\in E(T[S])}w(e)\le\sum_{v\in S}(2b(v)-D)
\qquad\text{for every } S\subseteq V(T).
\]
If the total edge weight is at most $7D/5$, then
\[
\sum_{e=uv\in E(T)}\frac{w(e)}{b(u)+b(v)-D/2}\le 1-\kappa.
\]
\end{lemma}

\begin{proof}
By scaling, we may assume $D=1$. The feasible choices of $(w,b)$ form a compact set, and each denominator is at least $1/2$. Thus it suffices to show that the sum is strictly less than one.

Let $W$ be the total edge weight. We may assume $W>0$. For each edge $uv$, let $z$ be the third vertex of $T$. Taking $S=V(T)$ gives
\[
b(u)+b(v)-1/2\ge W+1-b(z)\ge W.
\]
Summing over the edges gives an upper bound of one. If equality holds, then for every $uv$ with $w(uv)>0$ we have
\[
b(u)+b(v)-1/2=W\qquad\text{and}\qquad b(z)=1.
\]

Label the vertices of $T$ as $u,v,z$ so that $uv$ has the largest weight and $vz$ the smallest. If all three edges have positive weight, then $b(u)=b(v)=b(z)=1$, so the sum is $2W/3\le14/15$. If only $uv$ and $uz$ have positive weight, then $b(v)=b(z)=1$ and $W=w(uv)+w(uz)\le b(u)$. The denominator for $uv$ is therefore $b(u)+1/2>W$. Finally, if $uv$ is the only edge of positive weight, taking $S=\{u,v\}$ gives $W\le b(u)+b(v)-1<b(u)+b(v)-1/2$. In each case equality is impossible.
\end{proof}

\begin{lateproof}{Lemma~\ref{lem:margin}}
It remains to apply \cref{lem:triples} to each set $U$ of three vertices. Take the triangle on $U$ and give each edge $uv$ weight $m_H(u,v)$. To absorb the error in \textbf{\boldmath\ref{margin:cut-prime}}, set $D'=(1+\eps)D$ and $b(v)=D-d_{G-R}(v)+\eps D$ for each $v\in U$.
By the proof of \cref{clm:margin-pair}, $2d_{G-R}(v)\le D+\eps D/q\le D'$, so $D'/2\le b(v)\le D'$. The weighted degree at $v$ is $d_{H[U]}(v)\le d_H(v)\le D-d_{G-R}(v)\le b(v)$. For every $S\subseteq U$, \textbf{\boldmath\ref{margin:cut-prime}} gives
\[
2e_H(S)\le\sum_{v\in S}\bigl(D-2d_{G-R}(v)+\eps D\bigr)
=\sum_{v\in S}(2b(v)-D').
\]
Finally, \ref{margin:triples} gives $e_H(U)\le7D/5\le7D'/5$. Applying \cref{lem:triples} with $D'$ yields
\[
\sum_{\{u,v\}\subseteq U}\frac{m_H(u,v)}{b(u)+b(v)-D'/2}\le1-\kappa.
\]

For $e=uv\in E(H[U])$, the lower bound in the proof of \cref{clm:margin-pair} gives
\begin{align*}
\ell_e
&\ge b(u)+b(v)-D'/2-3\eps D/2-\eps D/q\\
&\ge (1-5\eps)\bigl(b(u)+b(v)-D'/2\bigr),
\end{align*}
since $b(u)+b(v)-D'/2\ge D'/2\ge D/2$. Grouping parallel edges now gives
\[
\sum_{e\in E(H[U])}\frac1{\ell_e}\le\frac{1-\kappa}{1-5\eps}
\le1-\frac{\kappa}{2}\le1-\frac cq,
\]
where the hierarchy gives $5\eps\le\kappa/2$ and $c\le\kappa/2$. All inequalities for vertices and odd sets hold with margin $c/q$, so \cref{thm:edmonds} gives $(1/\ell_e)_{e\in E(H)}\in(1-c/q)\MP(H)$. This completes the proof of \cref{lem:margin}.
\end{lateproof}

\section{Beyond Wegner's conjecture}\label{sec:final}

Our main theorem settles Wegner's conjecture for $\Delta\ge D_0$, leaving open the cases $4\le\Delta\le7$ and $8\le\Delta<D_0$.
Wegner's conjecture has several extensions. For planar graphs, Havet, van den Heuvel, McDiarmid and Reed~\cite{HvdHMR-short} proved that $\operatorname{ch}(G^2)\le(3/2+o(1))\Delta$ and conjectured that lists of size $\lfloor3\Delta/2\rfloor+1$ suffice for sufficiently large $\Delta$~\cite[Conjecture~6.2]{HvdHMR}. A different treatment of dense triangles gives $\operatorname{ch}(G^2)\le 3\Delta/2+C$ for an absolute constant $C$. Amini, Esperet and van den Heuvel~\cite{AEvdH} obtained the asymptotic list bound on every fixed surface as part of their work on $\Sigma$-colouring. A graph is \emph{$H$-minor-free} if $H$ cannot be obtained from a subgraph of it by contracting edges. For each fixed $s$, Havet, van den Heuvel, McDiarmid and Reed~\cite[Theorem~1.5]{HvdHMR} proved the same asymptotic list bound for $K_{3,s}$-minor-free graphs. We now turn to $K_t$-minor-free graphs and $K_{t,t}$-minor-free graphs.

For ordinary colouring, Hadwiger's conjecture extends the Four Colour Theorem to complete minors. Wagner~\cite{wagner1937} showed that the case $t=5$ of Hadwiger's conjecture is equivalent to the Four Colour Theorem.

\begin{conjecture}[Hadwiger, 1943~\cite{hadwiger1943}]
For every integer $t\ge2$, every $K_t$-minor-free graph is $(t-1)$-colourable.
\end{conjecture}

In 2026, Norin and Steiner~\cite{norinsteiner2026} proved the linear Hadwiger conjecture, showing that every $K_t$-minor-free graph is $O(t)$-colourable. Shortly afterwards, OpenAI~\cite{hadwigercounterexample} announced counterexamples to Hadwiger's conjecture. The square of each of these graphs is complete. In December, Postle and Wood~\cite{postlewood2026} showed that $200(t-1)$ colours suffice for every $K_t$-minor-free graph. More generally, Havet, van den Heuvel, McDiarmid and Reed asked how large the square chromatic number can be in a proper minor-closed family. A family $\mathcal F$ is \emph{minor-closed} if every minor of every graph in $\mathcal F$ also belongs to $\mathcal F$, and \emph{proper} if some graph does not belong to $\mathcal F$.

\begin{question}[Havet, van den Heuvel, McDiarmid and Reed~{\cite[Question~6.1]{HvdHMR}}]
Given a proper minor-closed family $\mathcal F$, what is the least constant $D_{\mathcal F}$ for which every $G\in\mathcal F$ satisfies
\[
\chi(G^2)\le (D_{\mathcal F}+o(1))\Delta(G)
\]
as $\Delta(G)\to\infty$?
\end{question}

We now consider how the coefficient $D_{\mathcal F}$ varies with $t$ when $\mathcal F$ is the family of $K_t$-minor-free graphs. For $K_4$-minor-free graphs, Lih, Wang and Zhu~\cite{lihwangzhu2003} proved the sharp bound $\chi(G^2)\le\lfloor3\Delta/2\rfloor+1$ for $\Delta\ge4$. For every even $\Delta\ge4$, a construction of Havet, van den Heuvel, McDiarmid and Reed~\cite[Section~6]{HvdHMR} gives a $K_5$-minor-free graph $G$ of maximum degree $\Delta$ with $\chi(G^2)\ge2\Delta$.\footnote{Havet, van den Heuvel, McDiarmid and Reed show that their graphs are $K_{4,4}$-minor-free. The argument below also shows that these graphs are $K_5$-minor-free.} For general $t$, we obtain the following bound.

\begin{theorem}\label{thm:minor-square-upper}
There is an absolute constant $C$ such that for every integer $t\ge3$, every $K_t$-minor-free graph $G$ of maximum degree $\Delta\ge1$ satisfies
\[
\chi(G^2)\le Ct^{2/3}\Delta+O_t(1).
\]
\end{theorem}

We use two results on complete minors.
\begin{theorem}[{Kim, Liu, Tang, Wang, Yang and Yang~\cite[Theorem~1.1]{kim-et-al-balanced}}]\label{thm:balanced-clique-subdivision}
There is an absolute constant $c_0>0$ such that, for every integer $t\ge3$, every graph of average degree at least $c_0\binom{t}{2}$ contains a subdivision of $K_t$ in which all edges of $K_t$ are replaced by paths of the same length.
\end{theorem}

\begin{theorem}[{DeVos, Dvo{\v r}{\'a}k, Fox, McDonald, Mohar and Scheide~\cite[p.~279]{devos-line-minor}}]\label{thm:devos-line-minor}
There is an absolute constant $c>0$ such that, for every simple graph $H$ of average degree $d>0$, the line graph $L(H)$ contains a complete minor of order at least $cd^{3/2}$.
\end{theorem}

\begin{lateproof}{Theorem~\ref{thm:minor-square-upper}}
Fix a nonempty set $S\subseteq V(G)$, and let $n=|S|$ and $d_S(x)=|N_G(x)\cap S|$. By \cref{thm:balanced-clique-subdivision}, every minor $H$ of $G$ has $O_t(|V(H)|)$ edges, since a subdivision of $K_t$ contains a $K_t$ minor. Start with $W=V(G)\setminus S$. Remove vertices from $W$ as long as every pair in $S$ with a common neighbour outside $S$ still has one in $W$. When no further vertex can be removed, each $w\in W$ is the only common neighbour in $W$ of some pair $u_w,v_w\in S$. These pairs are distinct, so the paths $u_wwv_w$ form a subdivision of a simple graph with $|W|$ edges and at most $n$ vertices. Thus $|W|=O_t(n)$, and hence
\[
\sum_{x\in S\cup W}d_S(x)\le 2e(G[S\cup W])=O_t(n).
\]

Let $X=\{x\in S\cup W:d_S(x)>\sqrt\Delta\}$. Then $|X|=O_t(n/\sqrt\Delta)$, and the vertices in $(S\cup W)\setminus X$ are common neighbours of at most $\sum_{x\in(S\cup W)\setminus X}\binom{d_S(x)}2=O_t(\sqrt\Delta\,n)$ pairs in $S$. In $G[S\cup X]$, whenever a vertex $y\in S\setminus X$ has two nonadjacent neighbours in $X$, contract $y$ onto one of them. Each contraction adds an edge within $X$. The resulting minor $M$ on $X$, obtained by deleting the remaining vertices outside $X$, has $O_t(|X|)$ edges. Thus the set $Z$ consisting of the contracted vertices and $S\cap X$ has size $O_t(|X|)$. For every $y\in S\setminus Z$, the set $N_G(y)\cap X$ is a clique in $M$. The number of pairs in $S$ with an endpoint in $Z$ and a common neighbour in $X$ is at most
\[
\Delta\sum_{x\in X}|N_G(x)\cap Z|\le 2\Delta e(G[X\cup Z])=O_t(\sqrt\Delta\,n).
\]

Let $J$ be the graph on $S\setminus Z$ joining pairs with a common neighbour in $X$, and choose one such neighbour as a witness for each edge. Select each vertex of $J$ independently with probability $p=1/(2\Delta)$. On the selected vertices, form a graph $F$ by keeping an edge of $J$ if its endpoints are the only selected neighbours of its witness. Each edge is kept with probability at least $p^2(1-\Delta p)=p^2/2$. Distinct edges of $F$ have distinct witnesses, and the witnesses of edges meeting at $y$ lie in the clique $N_G(y)\cap X$ in $M$. Thus $L(F)$ is a subgraph of $M$, so \cref{thm:devos-line-minor} gives
\[
\tfrac12p^2 e(J)\le\mathbb E e(F)
\le \tfrac12(t/c)^{2/3}\mathbb E|V(F)|
\le \tfrac12(t/c)^{2/3}pn.
\]
Together with $e(G[S])=O_t(n)$ and the two pair counts above, this bounds the average degree of $G^2[S]$ by $4(t/c)^{2/3}\Delta+A_t\sqrt\Delta$ for some $A_t$ depending only on $t$. Since $A_t\sqrt\Delta\le\Delta+A_t^2/4$ and $S$ was arbitrary, greedy colouring gives the result.
\end{lateproof}

The construction in \cref{prop:bipartite-square-lower} below shows that the exponent $2/3$ is best possible. We conjecture that $1+\eps$ suffices as the coefficient of $t^{2/3}\Delta$ for large $t$.

\begin{conjecture}\label{conj:complete-square-constant}
For every $\eps>0$, there is an integer $t_0=t_0(\eps)$ such that for each integer $t\ge t_0$ there is an integer $\Delta_0=\Delta_0(t,\eps)$ with the following property. Every $K_t$-minor-free graph $G$ of maximum degree $\Delta\ge\Delta_0$ satisfies
\[
\chi(G^2)\le (1+\eps)t^{2/3}\Delta.
\]
\end{conjecture}

We next consider the family $\mathcal F$ of $K_{t,t}$-minor-free graphs. For $t=3$, the theorem of Havet, van den Heuvel, McDiarmid and Reed~\cite[Theorem~1.5]{HvdHMR} and the planar examples give $D_{\mathcal F}=3/2$. For $t=4$, their construction with four groups gives $D_{\mathcal F}\ge2$. Havet, van den Heuvel, McDiarmid and Reed~\cite[Section~6]{HvdHMR} asserted that this construction generalises to give $D_{\mathcal F}\ge t/2$ for every $t\ge3$. However, this lower bound fails for all sufficiently large $t$. Since $K_{t,t}$ is a subgraph of $K_{2t}$, \cref{thm:minor-square-upper} gives $D_{\mathcal F}\le C(2t)^{2/3}<t/2$. The difficulty is that the generalised construction can contain a $K_{t,t}$ minor.

For $n\ge2$ and $m\ge1$, let $G_{n,m}$ consist of disjoint independent sets $V_1,\ldots,V_n$ of size $m$ and one vertex $x_{ij}$ for each $1\le i<j\le n$, with edges precisely from $x_{ij}$ to every vertex of $V_i\cup V_j$. For $n=4$, let $G^+_{4,m}$ be the supergraph obtained from $G_{4,m}$ by completing the common neighbourhood of each $V_i$ to a triangle. In $G^+_{4,m}$ the six vertices $x_{ij}$ induce the octahedron $L(K_4)$. In a minor model of $K_5$ or $K_{4,4}$ in $G^+_{4,m}$, no vertex in $V_i$ can form a branch set on its own, since it has degree three. Deleting it from a larger branch set preserves connectivity and all required adjacencies, since its neighbours form a clique. Such a model would therefore lie in the planar octahedron, a contradiction. Since $G_{4,m}$ is a subgraph of $G^+_{4,m}$, it too has neither minor.

If $2m\ge n-1$, then $\Delta(G_{n,m})=2m$. Any two vertices in $V_1\cup\cdots\cup V_n$ have a common neighbour, so this set forms a clique of order $nm=n\Delta(G_{n,m})/2$ in the square. Taking $n=t$ thus gives the desired clique, but may also introduce the excluded minor.

\begin{prop}\label{prop:group-construction}
There is an integer $t_0$ such that for all integers $t\ge t_0$ and $m\ge t-1$, the graph $G_{t,m}$ contains a $K_{t,t}$ minor.
\end{prop}

\begin{proof}
For each $i\in[t]$, choose distinct vertices $v_{ij}\in V_i$ for $j\in[t]\setminus\{i\}$. Contract each of the disjoint paths $v_{ij}x_{ij}v_{ji}$, $i<j$, to a vertex labelled $ij$. Two such vertices are adjacent precisely when their labels share an index, so they induce $L(K_t)$. Since $K_t$ has average degree $t-1$, \cref{thm:devos-line-minor} gives a complete minor in $L(K_t)$ of order at least $c(t-1)^{3/2}$. Choose $t_0$ so that $c(t-1)^{3/2}\ge 2t$ for every $t\ge t_0$. The result follows since $K_{t,t}$ is a subgraph of $K_{2t}$.
\end{proof}

We propose the following sharp leading constant.

\begin{conjecture}\label{conj:minor-square-constant}
For every $\eps>0$, there is an integer $t_0=t_0(\eps)$ such that for each integer $t\ge t_0$ there is an integer $\Delta_0=\Delta_0(t,\eps)$ with the following property. Every $K_{t,t}$-minor-free graph $G$ of maximum degree $\Delta\ge\Delta_0$ satisfies
\[
\chi(G^2)\le (1+\eps)t^{2/3}\Delta.
\]
\end{conjecture}

\Cref{conj:minor-square-constant} implies \cref{conj:complete-square-constant}, since $K_{t,t}$ contains a $K_t$ minor. Consider the following examples.

\begin{prop}\label{prop:bipartite-square-lower}
For every $\eps\in(0,1)$, there is an integer $t_0=t_0(\eps)$ with the following property. For each integer $t\ge t_0$ and each integer $D\ge1$, there is a $K_{t,t}$-minor-free graph $G$ of maximum degree $\Delta\ge D$ such that
\[
\omega(G^2)\ge(1-\eps)t^{2/3}\Delta.
\]
\end{prop}

\begin{proof}
Take $n=\lfloor(2-\eps)t^{2/3}\rfloor$ and choose $m$ so that $2m\ge\max\{D,n-1\}$. Then $\Delta(G_{n,m})=2m\ge D$. Clearly, the square of $G_{n,m}$ contains a clique of order $n\Delta/2$, so it suffices to show that $G_{n,m}$ has no $K_{t,t}$ minor. On $\{x_{ij}:1\le i<j\le n\}$, join each pair of vertices whose labels share an index, forming $L(K_n)$.

Suppose that the graph obtained by adding these edges has a $K_{t,t}$-minor model with branch sets $A_1,\ldots,A_t$ and $B_1,\ldots,B_t$. These $2t$ sets are pairwise disjoint and connected, and for each $i,j\in[t]$ there is an edge between $A_i$ and $B_j$. Let $u\in V_1\cup\cdots\cup V_n$ belong to one of the branch sets. By symmetry, suppose $u\in A_i$. If $A_i=\{u\}$, then $u$ has a neighbour in each of the $t$ disjoint sets $B_j$, whereas $u$ has degree $n-1<t$ for large $t$.

Thus $u$ has a neighbour $x$ in $A_i$. The neighbours of $u$ form a clique, so $A_i\setminus\{u\}$ is connected. Moreover, if $u$ has a neighbour $y\in B_j$, then $x$ is also adjacent to $y$. We may therefore delete $u$ and repeat the argument until every vertex in $V_1\cup\cdots\cup V_n$ has been removed from all the branch sets $A_i$ and $B_j$. These sets now form a $K_{t,t}$-minor model in $L(K_n)$.

\begin{claim}\label{clm:line-complete-exclusion}
Let $n,t\ge2$ be integers. If $(n-1)\bigl(\binom n2+2t\bigr)<4t^2$, then $L(K_n)$ has no $K_{t,t}$ minor.
\end{claim}

\begin{claimproof}
Suppose that $L(K_n)$ has a $K_{t,t}$-minor model. View its branch sets as edge sets $A_1,\ldots,A_t$ and $B_1,\ldots,B_t$ in $K_n$. For each vertex $v$ of $K_n$, let $a_v$ and $b_v$ count the sets on the two sides that meet $v$. Each of the $t^2$ pairs $(A_i,B_j)$ meets at some vertex, so $t^2\le\sum_v a_vb_v$. Since the sets are edge-disjoint, $a_v+b_v\le n-1$. Moreover, a connected graph with $s$ edges has at most $s+1$ vertices, so $\sum_v(a_v+b_v)\le\binom n2+2t$. Hence
\[
4t^2\le4\sum_v a_vb_v\le\sum_v(a_v+b_v)^2\le(n-1)\bigl(\tbinom n2+2t\bigr)<4t^2,
\]
a contradiction.
\end{claimproof}

For our choice of $n$, the ratio $(n-1)\bigl(\binom n2+2t\bigr)/t^2$ tends to $(2-\eps)^3/2<4$ as $t\to\infty$. Hence, for all sufficiently large $t$, \cref{clm:line-complete-exclusion} implies that $L(K_n)$ has no $K_{t,t}$ minor. Finally $n/2\ge(1-\eps)t^{2/3}$ for all sufficiently large $t$.
\end{proof}

\Cref{prop:bipartite-square-lower} attains the conjectured leading coefficient of $1$. For $K_t$-minor-free graphs, the same construction gives examples with $\chi(G^2)\ge (2^{-2/3}-o(1))t^{2/3}\Delta$, since $K_{\lfloor t/2\rfloor,\lfloor t/2\rfloor}$ is a subgraph of $K_t$. The gap between $2^{-2/3}$ in this construction and $1$ in \cref{conj:complete-square-constant} remains open.

\section*{Acknowledgement}
We thank Zhijun Lu and Qirui Ying for helpful discussions.

\section*{Statement of AI use}
We obtained the main result through several rounds of discussion with ChatGPT 6 Astra. During these discussions, we introduced new ideas and refined the proof. In particular, ChatGPT initially gave a probabilistic argument for recolouring the face interiors in Section~\ref{sec:completion}. We found that changing the recolouring procedure allowed us to give a new proof using the Combinatorial Nullstellensatz. Building on that result, we obtained the present proof, which substantially simplifies the original probabilistic argument. We also used ChatGPT 6.2 Astra and Claude Opus 5.5 to help reorganise, rewrite and polish the manuscript. We take full responsibility for the content of this paper.

\bibliographystyle{amsplain}
\bibliography{refs}

\end{document}